\documentclass[11pt,a4paper]{article}  
\usepackage[utf8]{inputenc}
\usepackage{amsmath}
\usepackage{amsfonts}
\usepackage{faktor}
\usepackage{hyperref,ulem}
\usepackage{cite}
\usepackage{stmaryrd}
\usepackage{color}
\usepackage{xcolor}
\newcommand{\rank}{{\rm rank}}

\newtheorem{theorem}{Theorem}[section]
\newtheorem{remarque}[theorem]{Remark}
\newtheorem{theoreme}[theorem]{Theorem}
\newtheorem{exemple}[theorem]{Example}
\newtheorem{corollaire}[theorem]{Corollary}

\newtheorem{lemme}[theorem]{Lemma}
\newtheorem{probleme}[theorem]{Problem}

\newtheorem{proposition}[theorem]{Proposition}
\usepackage{lipsum}
\usepackage{listings}
\usepackage{setspace}
\usepackage{graphicx}
\usepackage{amssymb}
\usepackage{tcolorbox} % pour les boîtes stylisées
\tcbuselibrary{theorems}
\tcbset{
    mybox/.style={
        enhanced,
        colback=blue!5,
        colframe=blue!50,
        fonttitle=\bfseries,
        coltitle=white,
        attach boxed title to top left={xShift=0.5cm,yshift=-2mm},
        boxed title style={colframe=black, colback=white},
        sharp corners,
        before skip=10pt,
        after skip=10pt,
        boxrule=0.5mm,
        width=\textwidth,
    }
}

\usepackage{cancel}
\usepackage{hyperref}

\definecolor{darkbrown}{rgb}{0.4, 0.26, 0.13}

\definecolor{brown}{rgb}{.4,.2,.1}

\definecolor{darkgreen}{rgb}{.1,.5,0}

\def\card{\operatorname{card}}
\def\supp{\operatorname{supp}}
\def\rank{\operatorname{rank}}
\def\dim{\operatorname{dim}}

\DeclareMathOperator{\spn}{span}

\usepackage[left=2 cm,right=2 cm,top=1.75 cm,bottom=1.75 cm]{geometry}
\title{Solution of the Bivariate Truncated Moment Problem \\ for Quasi-Flat Data}
  \author{Ra\'ul E. Curto, Fatiha El Kouraimi, Kaissar Idrissi, and El Hassan Zerouali}

\date{}

\begin{document}
\setstretch{1.5}
\maketitle

\begin{abstract}
We study the truncated moment problem for bivariate moment sequences using extension techniques for moment matrices $ M(n)$. \ Motivated by the flat extension theory of Curto and Fialkow  when $\operatorname{rank} M(n)=\operatorname{rank} M(n-1)$, we introduce the notion of \emph{$k$-quasi-flat} sequences, defined by the rank condition 
$$
\operatorname{rank} M(n)=\operatorname{rank} M(n-1)+k,
$$
where $M(n)$ denotes the associated moment matrix and $0 \le k \le n$. \ This notion extends the classical flat case ($k=0$) and provides a general structural framework to analyze truncated moment problems. \ We develop this approach and obtain a complete solution in the first nontrivial case $k=1$ (quasi-flat extension), establishing sufficient conditions for the existence of a representing positive Borel measure.\\
\textbf{Key words.} truncated moment sequence, moment matrix, representing measure,  quotient space, flat extension, quasi-flatness, spectral measure. \\
\textbf{Mathematics Subject Classification.} 44A60, 47A07, 47B02, 47B15, 11E39. 

\end{abstract}

\section{Introduction}
\hspace{1.25em}
Let $\mathbb{Z}_+ := \{0,1,2,\ldots\}$ denote the set of non-negative integers,  and for  $ n \in \mathbb{Z}_+ \cup \{+\infty\},$   let $\beta^{(n)} \equiv \{\beta_{ij}\}_{i,j \in \mathbb{Z}_+,\, i+j\le 2n}$ be a given bivariate sequence of real numbers. \ The associated moment problem asks whether there exists a positive Borel measure $\mu$ supported on $\mathbb{R}^2$ such that
\begin{equation}\label{R2MP-0}
\beta_{ij} = \int x^i y^j \, d\mu \quad \text{for all } i,j \in \mathbb{Z}_+ \text{ with } i+j\le 2n.
\end{equation}
If such a measure exists, it is called a \emph{representing measure} for the sequence $\beta^{(n)}$; a sequence that admits a representing measure is called a \emph{moment sequence}.

The case $n \in \mathbb{Z}_+$ corresponds to the \emph{truncated moment problem}, whereas $n = +\infty$ defines the \emph{full moment problem}. \ Tchakaloff's Theorem for scalar truncated moment sequences states that if a measure admits finite moments $s_k$ for every $k=0,\dots, n$, then $(s_0,\dots,s_n)$ admits a finitely atomic representing measure \cite{tcha}. 

Various authors have used this result to show that the full scalar moment problem and the truncated scalar moment problem are equivalent; this approach was initiated by J. Stochel in  \cite{Stochel2001}.

Accordingly, this paper focuses on the truncated moment problem, a topic that has been extensively studied by R.E.~Curto and L.A.~Fialkow \cite{CurtoFialkow1996, CurtoFialkow1998}. \ In particular, they  introduce a comprehensive framework based on the positivity and flatness of the associated \emph{moment matrix}
\begin{equation}\label{moment matrix}
M(n) := \bigl( \beta_{i+h,j+k} \bigr)_{i+j,\, h+k =0}^n.
\end{equation}
As a complementary result to Tchakaloff's Theorem for a scalar truncated moment sequence  $\beta^{(n)}$, it is shown that $\beta^{(n)} $ can be extended in a full moment sequence such that
\begin{equation}\label{rankmn} \operatorname{rank} M(\infty)= \operatorname{rank} M(n+1) = \operatorname{rank} M(n)+k,
\end{equation} 
for some $0\le k\le n+2$. \ So far, only the case of fully flat sequences (i.e., $\operatorname{rank} M(n) = \operatorname{rank} M(n+1)$) has been completely resolved. \ A key result in this case was obtained by Curto and Fialkow, who showed that if $M(n) \succeq 0$ is flat,  then $\beta^{(n)}$ admits a unique representing measure that is $\operatorname{rank} M(n)$-atomic. \ Moreover, if $M(n)$ admits a \emph{flat extension} $M(n+1)$, the sequence $\beta^{(n)}$ still admits a $\operatorname{rank} M(n)$-atomic representing measure.

Alternative approaches have been developed. \ In \cite{Laurent2005}, M. Laurent provided a proof based on Hilbert's Nullstellensatz, while F.-H. Vasilescu introduced in \cite{Vasilescu2011} a dimensional stability approach equivalent to flatness. \ Further authors have explored recursive sequences, matrix-valued extensions, and other generalizations; see, for example, \cite{Idrissi2022, Idrissi2023finite, Schmudgen2017}.

Beyond its central role in the moment problem, the theory of flatness has proven to be a powerful tool in operator theory \cite{CurLee2010,Lee2016} and polynomial optimization \cite{Lasser2001, Lasser2010, Laurent2009}, among other areas.

Despite these advances, the general problem of constructing a flat extension remains highly challenging. \ The main difficulty lies in determining the $n+1$ new columns corresponding to the moments 
$\{\beta_{ij}\}_{i+j=2n+1,\,2n+2}$, in order to keep the rank unchanged. \ This rigidity property forces the choice of  $2n+3$ new unknown entries, in such a way that the extended moment matrix $M(n+1)$ satisfies
$\operatorname{rank} M(n+1) = \operatorname{rank} M(n).$

To address this limitation, we introduce the notion of \emph{$k$-quasi-flatness}, a refined structural framework for the truncated moment problem. \ A truncated sequence $\beta^{(n)}$ is called $k$-quasi-flat, for $k = 0,1,\dots,n$, if its moment matrix satisfies
\begin{equation}\label{k-quasi-flat}
\operatorname{rank} M(n) =  \operatorname{rank} M(n-1) + k .
\end{equation}
\begin{remarque} We mention in passing that the identity  $\operatorname{rank} M(n+1) = \operatorname{rank} M(n) + n+2$ corresponds to the case when $M(n+1)$ is invertible. \ Thus, quasi-flatness implies that $M(n+1)$ is singular.
\end{remarque}
The concept of $k$-quasi-flatness offers two main advantages:
\begin{enumerate}
    \item \textbf{Reduced indeterminacy.} 
    A $k$-quasi-flat extension requires specifying only $n+2-k$ new columns, instead of the $n+2$ columns required in the classical flat case ($k=0$). 
    \ Consequently, the number of unknown moments to determine is significantly reduced, which simplifies the construction.

    \item \textbf{Generality.} 
    Allowing $k$ to vary relaxes the rank condition in \eqref{k-quasi-flat}, thereby covering every possible case.
    \ Indeed, every truncated sequence $\beta^{(n)}$ is $k$-quasi-flat for some $k \in \{0,\dots,n+2\}$. \ This observation suggests the following reformulation of the truncated moment problem: 
    \emph{for each $k$, determine necessary and sufficient conditions under which a $k$-quasi-flat sequence admits a representing measure.}
\end{enumerate}

In this paper, we focus on the first nontrivial case of the framework described above, namely $k=1$, which we refer to simply as the \emph{quasi-flat case}. \ Our main objective is to establish necessary and sufficient conditions ensuring that a quasi-flat truncated moment sequence admits a representing measure. \ A particular feature of the conditions we obtain is that they are explicit and can be verified directly through finite algebraic computations. \ In addition, we develop an algorithmic procedure, based on the Gram–Schmidt orthogonalization process, that facilitates the verification of several of these conditions. \ This procedure can be readily implemented in a programming language, such as Python, thereby providing an effective computational tool for testing the existence of representing measures in the quasi-flat setting.

%%%%%%%%%%%%%%%%%
%%%%%%%%%%%%%%%%%
%%%%%%%%%%%%%%%%%

\section{Preliminaries}

\hspace{1.25em}
In this section we introduce the notation and definitions used throughout the paper and present several tools needed for our analysis of truncated bivariate moment sequences. \ We also establish some necessary conditions that such sequences must satisfy in order to admit a representing measure.

Let $n \in \mathbb{Z}_+$ and let $\beta^{(n)}=\{\beta_{ij}\}_{i,j\in\mathbb{Z}_+,\, i+j\le 2n}$
be a finite sequence of real numbers. \ Suppose that $\beta^{(n)}$ admits a representing measure $\mu$ on $\mathbb{R}^2$, in the sense of the integral representation \eqref{R2MP-0} introduced in the previous section.

A first necessary condition arises from the positivity of the measure. \ Indeed, for any polynomial of degree at most $n$,
$P=\sum_{i+j\le n} p_{ij}\,x^i y^j,$
we have $P^2\ge0$, and therefore
\[
\int_{\mathbb{R}^2} P^2\,d\mu\ge 0.
\]
Expanding this integral using \eqref{R2MP-0} leads to the following \textbf{Positivity Condition}:
\[
\sum_{i+j\le n}\;\sum_{h+k\le n}
p_{ij}\,p_{hk}\,\beta_{i+h,\,j+k}\ge0.
\tag{C.N.1}\label{C.N.1}
\]
Condition \eqref{C.N.1} is equivalent to the positive semi-definiteness of the moment matrix 
$M(n)$. \ It is therefore natural to assume that the sequence $\beta^{(n)}$ satisfies the positivity condition \eqref{C.N.1}. 

In contrast with the single-variable truncated moment problem, to admit a representing measure, \eqref{C.N.1} is not sufficient in the bivariate case; see \cite{EasFia}, for example.

We next consider the bilinear form on $\mathbb{R}_\ell[x,y]$, for each $\ell = 1, \dots, n$, which will play a fundamental role in our analysis:
$$
\langle P, Q \rangle_{\beta(\ell)} := \sum_{i+j \le \ell} \sum_{h+k \le l} p_{ij}\, q_{hk}\, \beta_{i+h,\, j+k},
$$
where 
$P(x,y) = \sum_{i+j \le l} p_{ij}\, x^i y^j$ \; and \; $Q(x,y) = \sum_{h+k \le l} q_{hk}\, x^h y^k \in \mathbb{R}_\ell[x,y]$.

\begin{remarque}We have the following properties:
\begin{itemize}
    \item[1.]    $\beta^{(n)}$ satisfies condition \eqref{C.N.1}, if and only if the bilinear form $\langle \cdot , \cdot \rangle_{\beta(\ell)}$ is positive semi-definite.
    \item[2.] For $P = \sum_{i+j \le \ell} p_{ij}\, x^i y^j,  \quad
    Q = \sum_{h+k \le \ell} q_{hk}\, x^h y^k \in \mathbb{R}_\ell[x,y]$. 
    
    Writing 
   $$
    \widehat{P} =
    \begin{pmatrix}
    p_{00} \\ p_{10} \\ p_{01} \\ \vdots \\ p_{\ell0} \\ \vdots \\ p_{0\ell}
    \end{pmatrix}, \quad
    \widehat{Q} =
    \begin{pmatrix}
    q_{00} \\ q_{10} \\ q_{01} \\ \vdots \\ q_{\ell0} \\ \vdots \\ q_{0\ell}
    \end{pmatrix} \text{ and } \,
    M(\ell) =
    \begin{pmatrix}
    \beta_{00} & \beta_{10} & \cdots & \beta_{\ell0} & \cdots & \beta_{0\ell} \\
    \beta_{10} & \beta_{20} & \cdots & \beta_{\ell+1,0} & \cdots & \beta_{1\ell} \\
    \vdots & \vdots & \ddots & \vdots & & \vdots \\
    \beta_{\ell0} & \beta_{\ell+1,0} & \cdots & \beta_{2\ell,0} & \cdots & \beta_{\ell,\ell} \\
    \vdots & \vdots & & \vdots & \ddots & \vdots \\
    \beta_{0\ell} & \beta_{1\ell} & \cdots & \beta_{\ell,\ell} & \cdots & \beta_{0,2\ell}
    \end{pmatrix},
    $$
\end{itemize} we obtain 
$$
    \begin{aligned}
    \langle P, Q \rangle_{\beta(\ell)} &= \sum_{i+j \le \ell} \sum_{h+k \le \ell} p_{ij}\, q_{hk}\, \beta_{i+h,\, j+k} =  \widehat{P}^T M(\ell)  \widehat{Q}
    \end{aligned}
$$
In the sequel,  instead of   $\widehat{P}^T M(\ell)  \widehat{Q}$, we will simply write    ${P}^T M(\ell)  {Q}$.
\end{remarque}

The following proposition shows that multiplication by $x$ or $y$ defined above is self-adjoint (in $\mathbb{R}_{n-1}[x,y]$) with respect to the bilinear form 
$\langle \cdot, \cdot \rangle_{\beta(\ell)}$, a property that will be needed later.

\begin{proposition}\label{<xP,q>=<p,xQ>;n-1}
  Let $P,\ Q \in \mathbb{R}_{n-1}[x,y]$. \ Then 
  %such that $xP,\ xQ,\ yP,\ yQ \in \mathbb{R}_{n}[x,y]$.%
    \begin{itemize}
        \item [i.] $\langle xP, Q \rangle_{\beta(n)}=\langle P, xQ \rangle_{\beta(n)}$,
        \item [ii.] $\langle yP, Q \rangle_{\beta(n)}=\langle P, yQ \rangle_{\beta(n)}$,
        \item [iii.] $\langle xP, yQ \rangle_{\beta(n)}=\langle yP, xQ \rangle_{\beta(n)}$.
    \end{itemize}
\end{proposition}
\textit{Proof}. \ Let $P = \sum_{i+j \le n-1} p_{ij}\, x^i y^j,  \quad
    Q = \sum_{h+k \le n-1} q_{hk}\, x^h y^k \in \mathbb{R}_\ell[x,y].$ \\
 $(i)$ We compute
    $$
    \begin{aligned}
    \langle xP, Q \rangle_{\beta(n)}
    &= \langle \sum_{i+j\le n-1} p_{ij}x^{i+1}y^j,\ \sum_{h+k\le n-1} q_{hk}x^hy^k \rangle_\beta \\
    &= \sum_{i+j\le n-1}\sum_{h+k\le n-1} p_{ij}q_{hk}\,\beta_{i+1+h,\;j+k}\\
    &=  \sum_{i+j\le n-1}\sum_{h+k\le n-1} p_{ij}q_{hk}\,\beta_{i+h+1,\;j+k} \\
    &=\langle P, xQ \rangle_{\beta(n)}.
    \end{aligned}
    $$
    The proof of $(ii)$ and $(iii)$ follows the same arguments as in (i).
\hfill $\square$

On the space $\mathbb{R}_\ell[x,y]$, we define a semi-norm induced by the bilinear form $\langle \cdot , \cdot \rangle_\beta$ as
\[
\|P\|^2_{\beta(\ell) }:= \langle P, P \rangle_{\beta(\ell)}  = \sum_{i+j \le \ell} \sum_{h+k \le \ell} p_{ij}\, p_{hk}\, \beta_{i+h,j+k}.
\]
 Clearly, the semi-norm $\|\cdot\|_\beta$ is a  norm if and only if $M(\ell)$ is positive definite.\\
The kernel of this semi-norm, called the null space, is defined by
\[
\mathcal{N}_\ell := \{ P \in \mathbb{R}_\ell[x,y] \;:\; \|P\|_{\beta(\ell) }= 0 \}.
\tag{N.S}\label{null space}
\] 
Since, for $P \in \mathbb{R}_\ell[x,y]\subset  \mathbb{R}_{\ell+1}[x,y]$, we clearly have 
$ \|P\|_{\beta(\ell) }= \|P\|_{\beta(\ell+1) }$, it follows that 
 $$
 \mathcal{N}_\ell \subset \mathcal{N}_{\ell+1}, \qquad \text{ for every } \ \ell=0, \dots,n-1. 
 $$ 
In the sequel, we will omit any reference to $\ell$, we will simply write $ \|.\|_{\beta(\ell) }= \|.\|_{\beta }$ and $\langle 
., .\rangle_{\beta(\ell)}  =\langle ., . \rangle_\beta$. 

We  consider the quotient space
\[
\mathcal{H}_\ell := \mathbb{R}_\ell[x,y] / \mathcal{N}_\ell \label{quotient space}. \tag{Q.S} 
\]
equipped with the inner product 
\[
\langle [P]_\ell, [Q]_\ell \rangle_\beta = \langle P, Q \rangle_\beta, \ \ \text{where } [P]_\ell = P + \mathcal{N}_\ell.
\]
Since $\mathbb{R}_\ell[x,y]$ is finite-dimensional, the quotient space $\mathcal{H}_\ell$, which is a Hilbert space, is also finite-dimensional; we denote its dimension by $d_\ell$.

The following proposition relates the rank of the moment matrix to the dimension of $\mathcal{H}_n$, providing a key structural property of truncated sequences satisfying \eqref{C.N.1}.

\begin{proposition} \label{dim H_n = rank M(n)} \ Let $\beta^{(n)} := (\beta_{ij})_{\,i+j \le 2n,\, i,j \in \mathbb{Z}_+} \subset \mathbb{R}$ be a sequence satisfying the positivity condition \eqref{C.N.1}. \ Then
\[
\operatorname{rank} M(n) = \dim \mathbb{R}_n[x,y] / \mathcal{N}_n = d_n. 
\]

\end{proposition}
\textit{Proof}. \ It suffices to note that $\mathcal{N}_n= ker(M(n))$. \ Indeed, 
$$
P \in \mathcal{N}_n \iff  \sum_{i+j\le n-1}\sum_{h+k\le n-1} p_{ij}q_{hk}\,\beta_{i+h+1,\;j+k}=0 $$
and then
$$
0= \sum_{i+j\le n-1}\sum_{h+k\le n-1} p_{ij}q_{hk}\,\beta_{i+h+1,\;j+k}=\langle P^T,M(\ell)P\rangle=\|M(\ell)^\frac{1}{2}P\|.
$$ 
This is equivalent to $P\in \ker( M(\ell)^\frac{1}{2})=\ker(M(\ell))$. \ The proof is completed by appealing to the fundamental theorem of linear algebra.  \hfill $\square$

Since the quotient space $\mathcal{H}_n := \mathbb{R}_n[x,y]/\mathcal{N}_n$ is finite-dimensional, with
$\dim(\mathcal{H}_n)=d_n$, it admits an orthonormal basis of the form
$$
\big\{\, b_1+\mathcal{N}_n,\dots, b_{d_n}+\mathcal{N}_n \,\big\},
$$
where each $b_i \in \mathbb{R}_n[x,y]$. \ We set
$$
B_n := \operatorname{span}\{b_1,\dots,b_{d_n}\}\subset \mathbb{R}_n[x,y].
$$
The next result provides a fundamental decomposition of the polynomial space, which will play a central role in our analysis of truncated sequences.

\begin{lemme}
Under the notation above, one has the direct sum decomposition
$$
\mathbb{R}_n[x,y] = B_n \oplus \mathcal{N}_n.
$$
\end{lemme}
\textit{Proof}. \ Let $a_1, a_2,\cdots, a_k$ be a basis in $\mathcal{N}_n$ and let us show that ${\mathcal B}=(b_1,\cdots,b_{d_n},a_1,\cdots,a_k)$ is a basis in $\mathbb{R}_n[x,y]$. \ Using Proposition \ref{dim H_n = rank M(n)}, we have  $\card \; {\mathcal B}=d_n+k=\dim \mathbb{R}_n[x,y]$, and hence it suffices to prove that  ${\mathcal B}$ is linearly independent. \ To this aim, we show that $B_n \cap \mathcal{N}_n=\{0_{\mathbb{R}_n[x,y]}\}$. \ Let $P \in B_n \cap \mathcal{N}_n$. \ Since $P\in B_n$, there exist scalars
$\alpha_1,\dots,\alpha_{d_n}\in\mathbb{R}$ such that $P=\sum_{i=1}^{d_n}\alpha_i b_i.$
 \ Moreover, 
$$
\begin{aligned}
P \in \mathcal{N}_n 
&\Longrightarrow [P]_n = 0 \\
&\Longrightarrow \sum_{i=1}^{d_n} \alpha_i (b_i + \mathcal{N}_n) = 0 \\
&\Longrightarrow \alpha_i = 0, \quad i = 0, \dots, d_n.
\end{aligned}
$$
Thus, $P=0_{\mathbb{R}_n[x,y]}$, and therefore $B_n \cap \mathcal{N}_n=\{0_{\mathbb{R}_n[x,y]}\}$. \hfill $\square$

The following example provides a concrete illustration of the direct sum decomposition of 
\(\mathbb{R}_2[x,y]\) into the subspace \(\mathcal{B}_2\) and the null space 
\(\mathcal{N}_2\) for a specific moment matrix \(M(2)\).

\begin{exemple} \label{R_n[X,Y]=B_n+I_n}
\ Consider the following moment matrix 
$$
M(2) = 
\begin{pmatrix}
5 & 0 & 0 & 2 & 0 & 2 \\
0 & 2 & 0 & 0 & 0 & 0 \\
0 & 0 & 2 & 0 & 0 & 0 \\
2 & 0 & 0 & 2 & 0 & 2 \\
0 & 0 & 0 & 0 & 2 & 0 \\
2 & 0 & 0 & 2 & 0 & 2 \\
\end{pmatrix}.
$$
It is straightforward to construct the orthonormal  basis $(e_1, \ldots, e_6)$ of $\mathbb{R}^6$ given by
\begin{align*}
\mathbf{e}_1 &= 
\begin{pmatrix} 0, \ 0, \ 0, \ 0, \ 1, \ 0 \end{pmatrix}^T,\\
\mathbf{e}_2 &= 
\frac{1}{\sqrt{2}} \begin{pmatrix} 0, \ 0, \ 0, \ 1, \ 0, \ -1 \end{pmatrix}^T, \\
\mathbf{e}_3 &= 
\frac{1}{\sqrt{2}} 
\begin{pmatrix} 0, \ 1, \ 0, \ 0, \ 0, \ 0 \end{pmatrix}^T, \\ 
\mathbf{e}_4 &= \frac{1}{\sqrt{2}}
\begin{pmatrix} 0, \ 0, \ 1, \ 0,\ 0, \ 0 \end{pmatrix}^T, \\
\mathbf{e}_5 &= 
\frac{\sqrt{6}}{6\sqrt{7\sqrt{33} + 55}} \begin{pmatrix} 1+\sqrt{33}, \ 0, \ 0, \ 4, \ 0, \ 4 \end{pmatrix}^T, \\
\mathbf{e}_6 &=
\frac{\sqrt{6}}{6\sqrt{55 - 7\sqrt{33}}} \begin{pmatrix} 1-\sqrt{33}, \ 0, \ 0, \ 4, \ 0, \ 4 \end{pmatrix}^T.
\end{align*}

The associated family  $(u_1, \ldots, u_6)$ defines a basis of $\mathbb{R}_2[x,y]$, where
$$
\mathbf u_1=xy,\qquad
\mathbf u_2=\frac{1}{\sqrt{2}}(x^2-y^2),\qquad
\mathbf u_3=\frac{1}{\sqrt{2}}x,\qquad
\mathbf u_4=\frac{1}{\sqrt{2}}y,
$$
$$
\mathbf{u}_5 = \frac{\sqrt{6}}{6\sqrt{7\sqrt{33} + 55}} \left[ (1+\sqrt{33}) + 4x^2 + 4y^2 \right], \qquad
\mathbf{u}_6 = \frac{\sqrt{6}}{6\sqrt{55 - 7\sqrt{33}}}  \left[ (1-\sqrt{33}) + 4x^2 + 4y^2 \right].
$$ 
A direct computation shows that $
\| u_i\|_\beta^2=1, \text{ for  }\ i=3,4,5,6,  $ and that
$$
 \| u_1\|_\beta^2=\| xy\|_\beta^2 = e_1^T M(2) e_1 =0 \ \text{ and } \ \ \|u_2\|_\beta^2= \| \frac{1}{\sqrt{2}}(x^2 -y^2)\|_\beta^2 = e_2^T M(2) e_2 =0
 $$
Consequently,
 \begin{equation*}
     \mathcal{N}_2 = \spn\{xy\; , \; \frac{1}{\sqrt{2}} (x^2 - y^2) \}\end{equation*} 
 and 
\begin{equation*}
\begin{aligned}
\mathcal{B}_2 = \spn\Bigg\{&
\frac{1}{\sqrt{2}}x,\;
\frac{1}{\sqrt{2}}y,
\frac{\sqrt{6}}{6\sqrt{7\sqrt{33}+55}}
\left[(1+\sqrt{33})+4x^2+4y^2\right],\\
&\frac{\sqrt{6}}{6\sqrt{55-7\sqrt{33}}}
\left[(1-\sqrt{33})+4x^2+4y^2\right]
\Bigg\}.
\end{aligned}
\end{equation*}
Therefore, we obtain the direct sum decomposition
$$
\mathbb{R}_2[x, y] = \mathcal{B}_2 \oplus \mathcal{N}_2.
$$
\end{exemple}

The following proposition characterizes the structure of the extended null space 
$\mathcal{N}_n^{+1}$ and shows that, when restricted to polynomials of degree at most $n$, it coincides with $\mathcal{N}_n$. \ This observation will allow us to formulate our second necessary condition for a sequence to be a moment sequence.

\begin{proposition}\label{necessary for C.N.2}
    Let $\beta^{(n)} := (\beta_{ij})_{\,i+j \le 2n,\, i,j \in \mathbb{Z}_+ } \subset \mathbb{R}$ be a moment sequence and define $$
    \mathcal{N}_n^{+1}:=  \mathbb{R}_1[x,y] \mathcal{N}_n:=\mathcal{N}_n+x\mathcal{N}_n+y\mathcal{N}_n.
    $$
    Then:  
    \begin{enumerate}
    \item [i.] $\mathcal{N}_n^{+1}\subseteq\mathcal{N}_{n+1}.
    $
    \item [ii.]  $\mathcal{N}_n^{+1} \cap \mathbb{R}_n[x,y]=\mathcal{N}_n.
    $
    \end{enumerate}
\end{proposition}
\textit{Proof}. \ $(i)$ Since $\beta^{(n)}$ admits a representing measure $\mu$, it admits a finitely atomic representing measure $\nu$ (by Tchakaloff's Theorem \cite{tcha}); thus, the moment sequence $\beta^{(n)}$ can be extended to a full moment sequence 
$\tilde{\beta} = (\tilde{\beta}_{ij})_{i,j \in \mathbb{Z}_+}$ given by
\[
\tilde{\beta}_{ij} := \int_{\mathbb{R}^2} x^i y^j \, d\nu(x,y), \quad i,j \in \mathbb{Z}_+,
\]
which is a moment sequence (cf.\ \cite{Stochel2001}). \ Therefore, the quotient spaces $(\mathcal{H}_{n+1},\langle , \rangle_{\beta})$ and $(\mathcal{H}_{n+2},\langle , \rangle_{\beta})$ are well-defined.\\
Let $I=I_0+xI_1+yI_2 \in \mathcal{N}_n^{+1}$, where $I_0,I_1$ and $I_2$ belong to $\mathcal{N}_n$. \ Then
$$
\begin{aligned}
\|I\|_{\beta}^2&= \langle I_0+xI_1+yI_2, I \rangle_{\beta} \\
& =\langle I_0, I \rangle_{\beta}+ \langle xI_1, I \rangle_{\beta}+ \langle yI_2, I \rangle_{\beta}\\
&=\langle I_0, I \rangle_{\beta}+\langle I_1, xI \rangle_{\beta}+ \langle I_2, yI \rangle_{\beta}\\
&=0 \qquad \qquad \qquad \qquad \qquad \text{(by the Cauchy-Schwarz inequality)}.
\end{aligned}
$$
Thus $I \in \mathcal{N}_{n+1}$. \\
$(ii)$ This follows directly from $(i)$ since  $ \mathcal{N}_n \subseteq \mathbb{R}_n[x,y] \cap\mathcal{N}_n^{+1}   \subseteq \mathbb{R}_n[x,y]\cap \mathcal{N}_{n+1} =  \mathcal{N}_n$.
\hfill $\square$

Using the structure of the extended null space $\mathcal{N}_n^{+1}$ established in the previous proposition, we can now state a second necessary condition for a sequence to be a moment sequence.

\begin{corollaire}$($\emph{\textbf{Extended Null Space Condition}}$)$
 Let $\beta^{(n)} = (\beta_{ij})_{\,i+j \le 2n,\, i,j \in \mathbb{Z}_+ } \subset \mathbb{R}$, be a moment sequence. \ Then
\[
\displaystyle 
B_n \cap \mathcal{N}_n^{+1} = \{0_{\mathbb{R}_n[x,y]}\}
\qquad \tag{C.N.2} \label{C.N.2}
\]

 \end{corollaire}
 \textit{Proof}. \ Indeed, 
 $B_n \cap \mathcal{N}_n^{+1}= (B_n\cap \mathbb{R}_n[x,y]) \cap \mathcal{N}_n^{+1}= B_n\cap (\mathbb{R}_n[x,y] \cap \mathcal{N}_n^{+1})=B_n\cap \mathcal{N}_n =  \{0_{\mathbb{R}_n[x,y]}\} $.
\hfill $\square$ 

\begin{comment}
The following example shows that when the extended null space condition \eqref{C.N.2} fails, the corresponding matrix cannot represent a moment sequence.
\end{comment}

\section{Representing measures for quasi-flat bivariate sequences}

\hspace{1.25em}
In the present section, we consider a truncated sequence $\beta^{(n)} \equiv \{\beta_{ij}\}_{i,j\in\mathbb{Z}_+,\, i+j\le 2n}$, with $n\in\mathbb{Z}_+$, and assume that it is quasi-flat. \ Equivalently, the
associated quotient spaces
$\mathcal{H}_n := \mathbb{R}_n[x,y] / \mathcal{N}_n$ satisfy the incremental dimension condition
\[
d_n := \dim \mathcal{H}_n = 1 + \dim \mathcal{H}_{n-1}.
\]

Let \label{ONB} $\{ b_1 + \mathcal{N}_n,\, \ldots,\, b_{d_n-1} + \mathcal{N}_n,\, b_{d_n} + \mathcal{N}_n \}$ be an orthonormal basis of \(\mathcal{H}_n\), where
\(b_1, \ldots, b_{d_n-1} \in \mathbb{R}_{n-1}[x,y]\) and
\(b_{d_n} \in \mathbb{R}_{n}[x,y]\). 

The next lemma describes how the top-degree basis element $b_{d_n}$ interacts with the multiplication operators $x$ and $y$. \ It describes how $x b_{d_n}$ and $y b_{d_n}$ decompose relative to $\mathcal{B}_n$ and $\mathcal{N}_n^{+1}$, yielding necessary conditions for quasi-flatness.

\begin{lemme} \label{C.N.3lem}
Let $\beta^{(n)} = \{\beta_{ij}\}_{i+j \le 2n} \subset \mathbb{R}$ be a truncated quasi-flat moment sequence, and let $\mathcal{N}_n^{+1}$  and $\mathcal{B}_n$  be  as above. \ Set
\[
\Gamma_x := \sum_{i=1}^{d_n-1} \langle b_{d_n}, x b_i\rangle_n \, b_i, 
\qquad
\Gamma_y := \sum_{i=1}^{d_n-1} \langle b_{d_n}, y b_i\rangle_n \, b_i.
\]
Then the following  holds:
\begin{equation}\tag{C.N.3}\label{C.N.3}
\begin{array}{l}
i)\,  \mbox{If } \quad x b_{d_n} \in \mathcal{B}_n \oplus \mathcal{N}_n^{+1} 
\;\mbox{then  }\, \,  x b_{d_n} - \Gamma_x \in \spn\{b_{d_n}\} \oplus \mathcal{N}_n^{+1},\\[0.3em]
ii) \,  \mbox{If }  \quad y b_{d_n} \in \spn\{x b_{d_n}\} + \mathcal{B}_n + \mathcal{N}_n^{+1} 
\;\;\mbox{then  } \, \; y b_{d_n} - \Gamma_y \in \spn\{b_{d_n},\, x b_{d_n}-\Gamma_x\} + \mathcal{N}_n^{+1}.
\end{array}
\end{equation}
\end{lemme}

\textit{Proof}. \ Since $\beta^{(n)}$ is a moment sequence, the quotient space $(\mathcal{H}_{n+1},\langle , \rangle_\beta)$ is well-defined, as in the proof of Proposition \ref{necessary for C.N.2}.\\
$i)$ Suppose that $x b_{d_n}\in \mathcal B_n \oplus \mathcal N_n^{+1}$ and write $x b_{d_n}=\sum\limits_{i=1}^{d_n} c_i b_i +I$, where $c_i \in \mathbb{R},\, i=1,\dots,d_n$ and $I \in \mathcal{N}_n^{+1}$. \ For $i=1,\dots,d_n -1$, using the fact that
$$
\begin{aligned}
\langle b_{d_n}, x b_i \rangle_\beta
&= \langle x b_{d_n}, b_i \rangle_\beta, \  \ \text{(by Proposition } \ref{<xP,q>=<p,xQ>;n-1})
\end{aligned}
$$
we obtain
$$
\langle b_{d_n}, x b_i \rangle_\beta
= \langle \sum_{j=1}^{d_n} c_j b_j + I,\, b_i \rangle_\beta
= c_i.
$$
Thus,
$$
\begin{aligned}
x b_{d_n}-\Gamma_x&=\sum\limits_{i=1}^{d_n} c_i b_i +I-\sum\limits_{i=1}^{d_n-1} c_i b_i, \\
&=c_{d_n} b_{d_n}+I \in \spn\{b_{d_n}\}\oplus \mathcal N_n^{+1}.
\end{aligned}
$$
$ii)$ \ Now assume that $y b_{d_n}\in \spn\{x b_{d_n}\}+\mathcal B_n+\mathcal N_n^{+1}$, so that $y b_{d_n}=\alpha x b_{d_n}+ \sum\limits_{i=1}^{d_n} c_i b_i +I$, with $\alpha, \ \ c_i \in \mathbb{R}, \ i=1,\dots,d_n$ and $I \in \mathcal N_n^{+1}$. \ Proceeding as above,
$$
\begin{aligned}
    \langle b_{d_n},y b_i\rangle_\beta=  \langle  y b_{d_n},b_i\rangle_\beta=\langle \alpha x b_{d_n}+ \sum\limits_{j=1}^{d_n} c_j b_j +I,b_i\rangle_\beta=\alpha \langle  x b_{d_n}.
,b_i\rangle_\beta+c_i.
\end{aligned}
$$
Therefore, 
$$
\begin{aligned}
\Gamma_y=\alpha \sum\limits_{i=1}^{d_n-1}\langle   b_{d_n}
,x b_i\rangle_\beta b_i+\sum\limits_{i=1}^{d_n-1}c_i b_i=\alpha \Gamma_x+\sum\limits_{i=1}^{d_n-1}c_i b_i.
\end{aligned}
$$
Finally,
$$
\begin{aligned}
    y b_{d_n}-\Gamma_y&= \alpha x b_{d_n}+ \sum\limits_{i=1}^{d_n} c_i b_i +I-\alpha \Gamma_x-\sum\limits_{i=1}^{d_n-1}c_i b_i\\
&=\alpha (x b_{d_n}-\Gamma_x)+c_{d_n} b_{d_n}+I \in \spn\{b_{d_n},\, x b_{d_n}-\Gamma_x\}+\mathcal N_n^{+1}.
\end{aligned}
$$
\hfill $\square$
\begin{remarque}
In Lemma \ref{C.N.3lem}, when we  simultaneously have
$xb_{d_n}\notin B_n\oplus N_n^{+1}$, and $
yb_{d_n}\notin span\{xb_{d_n}\}+B_n+N_n^{+1}$ (as shown in the example below), the condition C.N.3 is clearly satisfied by default.\end{remarque}

\begin{exemple}{\it We present a} quasi-flat example where both hypotheses of Lemma~3.1 fail.\\
Take $n=1$, so  $\{1,x,y\}$ is the   basis of ${\mathbb R}_1[x,y]$   and
$\dim{\mathbb R}_1[x,y]=3$. We construct a moment matrix $M(1)$ of rank $2$ with
$M(0)$ of rank $1$, so that   the quasi-flat condition holds with $k=1$.\\
Let
\[
M(1)=
\begin{pmatrix}
\beta_{00} & \beta_{10} & \beta_{01}\\
\beta_{10} & \beta_{20} & \beta_{11}\\
\beta_{01} & \beta_{11} & \beta_{02}
\end{pmatrix}
=
\begin{pmatrix}
2 & 1 & 1\\
1 & 1 & 0\\
1 & 0 & 1
\end{pmatrix}.
\]
It is not difficult to see that \( 
\mu=\delta_{(1,0)}+\delta_{(0,1)}
\) is a representing measure for $(\beta_{ij})_{i+j\le 2}$. In addition $\rank M(1)=2$ and  $\rank M(0)=1$; therefore, $ M(1)$ is a quasi-flat extension of $M(0)$.\\
We start by computing the null space and an orthonormal basis. 
For $P(x,y)=a+bx+cy\in{\mathbb R}_1[x,y]$,
\[
\|P\|_\beta^2
=
\hat P
M(1) \hat P^t
=
2a^2+2ab+2ac+b^2+c^2= 
=
2\Bigl(a+\frac{b+c}{2}\Bigr)^2+\frac{(b-c)^2}{2}.
\]
Hence $\|P\|_\beta=0$ iff $b=c$ and $a=-b$, so that 
$\mathcal{N}_1=span\{x+y-1\}.$\\
Thus ${\mathcal H}_1={\mathbb R}_1[x,y]/\mathcal{N}_1$ has dimension $2$. An orthonormal basis is
$(b_1,b_2) =(\frac{1}{\sqrt2},\frac{x-y}{\sqrt2}).$
Indeed,\\  $$\langle b_1,b_1\rangle_\beta=\frac{\beta_{00}}{2}=1,
\langle b_1,b_2\rangle_\beta=\frac{(\beta_{10}-\beta_{01})}{2}=0, \mbox{ and
 } \|b_2\|_\beta=\frac{\|x-y\|_\beta^2}{2}=\frac{\beta_{20}-2\beta_{11}+\beta_{02}}{2}=1.$$ In the notation of Lemma \ref{C.N.3lem} with $n=1$, we have:
\[
d_1=2,\qquad B_1=span\{b_1\}=span\{1\},\qquad b_{d_1}=b_2=\frac{x-y}{\sqrt2}.
\]
{\it We now establish that the hypothesis in} (i) fails. \ We have
$x\mathcal{N}_1=span\{x^2+xy-x\},$ 
$y\mathcal{N}_1=span\{xy+y^2-y\}$ and then \\  $\mathcal{N}_1^{+1}=span\{x+y-1,\ x^2+xy-x,\ xy+y^2-y\}.$
Therefore
\[
B_1\oplus\mathcal{N}_1^{+1}
=
span\{1,\ x+y-1,\ x^2+xy-x,\ xy+y^2-y\}.
\]
A general element of this space has the form
\[\begin{array}{lll}
P(x,y)&=&\alpha\cdot 1+\beta(x+y-1)+\gamma(x^2+xy-x)+\delta(xy+y^2-y)\\ &=&\alpha-\beta +(\beta-\gamma)x+(\beta-\delta)y+\gamma x^2+(\gamma+\delta)xy +\delta y^2.\end{array}
\]
 Now it is clear that the equality 
\[
xb_2=\frac{x^2-xy}{\sqrt2}=\alpha-\beta +(\beta-\gamma)x+(\beta-\delta)y+\gamma x^2+(\gamma+\delta)xy +\delta y^2
\]
 forces $\alpha=\beta=\gamma =\delta = 0 $ and thus
$xb_2\notin B_1\oplus\mathcal{N}_1^{+1},$
so the hypothesis in (i) fails.\\
Next, we show that the {\it hypothesis in (ii) also fails.}
The space $span\{xb_2\}+B_1+\mathcal{N}_1^{+1}$ is spanned by
\[
\{x^2-xy,\ 1,\ x+y-1,\ x^2+xy-x,\ xy+y^2-y\}.
\]
A general element has the form
\[
\begin{array}{lll}
P(x,y) &=&\lambda(x^2-xy)+\alpha+\beta(x+y-1)+\gamma(x^2+xy-x)+\delta(xy+y^2-y)\\
&=& \alpha-\beta+ (-\gamma+\beta)x+( \beta-\delta)y + (\lambda+\gamma)x^2+( -\lambda+\gamma+\delta)xy+\delta y^2.
\end{array}
\]
Now, writing 
\[
yb_2=\frac{xy-y^2}{\sqrt2}=\alpha-\beta+ (-\gamma+\beta)x+( \beta-\delta)y + (\lambda+\gamma)x^2+( -\lambda+\gamma+\delta)xy+\delta y^2
\]
gives
\[
\delta=-\frac{1}{\sqrt2},\qquad
\beta=\delta=-\frac{1}{\sqrt2},\qquad
\gamma=\beta=-\frac{1}{\sqrt2},\qquad
\lambda=-\gamma=\frac{1}{\sqrt2},
\]
which forces that  the $xy$-coefficient equals $ -\frac{3}{\sqrt2}$,
which contradicts the required value $1/\sqrt2$.\\ Hence
$yb_2\notin\ span\{xb_2\}+B_1+\ \mathcal{N}_1^{+1},$
so the hypothesis in (ii) also fails.\\ 
\end{exemple}
Owing to the symmetric roles of $x$ and $y$, the above necessary condition for quasi-flatness admits a completely analogous version obtained by interchanging the variables $x$ and $y$.

\begin{lemme} \label{C.N.3'lem}
Under the same assumptions as in Lemma \ref{C.N.3lem}, the following symmetric version holds.
\begin{equation}
\tag*{(C.N.3)'} \label{C.N.3'}
\begin{array}{l}
i)\,  \mbox{If }  \quad y b_{d_n} \in \mathcal{B}_n \oplus \mathcal{N}_n^{+1} 
\;\mbox{then  }\, \, y b_{d_n} - \Gamma_y \in \spn\{b_{d_n}\} \oplus \mathcal{N}_n^{+1},\\[0.3em]
ii)\,  \mbox{If } \quad x b_{d_n} \in \spn\{y b_{d_n}\} + \mathcal{B}_n + \mathcal{N}_n^{+1} 
\;\mbox{then  }\, \, x b_{d_n} - \Gamma_x \in \spn\{b_{d_n},\, y b_{d_n}-\Gamma_y\} + \mathcal{N}_n^{+1}.
\end{array}
\end{equation}
\end{lemme}
\textit{Proof}. \ The proof proceeds exactly as in Lemma \eqref{C.N.3lem}.
\hfill $\square$

\begin{comment}
The proof follows from that of Lemma \eqref{C.N.3lem} by interchanging the roles of $x$ and $y$.
\end{comment}
In the sequel, we will assume that our truncated sequence \(\beta^{(n)}\) satisfies the three necessary conditions 
\eqref{C.N.1}, \eqref{C.N.2}, and \eqref{C.N.3}. \ Under this assumption, it is easy to  verify that
\begin{equation}\label{}
\mathbb{R}_{n+1}[x,y]
= \spn\{x b_{d_n},\, y b_{d_n}\} + (\mathcal{B}_n \oplus \mathcal{N}_n^{+1}).
\end{equation}
For each $i = 1, \dots, d_n - 1$, define the coefficients
\[
\gamma_i := \langle b_{d_n}, x b_i \rangle_\beta \quad \text{and} \quad
\gamma'_i := \langle b_{d_n}, y b_i \rangle_\beta.
\]
\phantomsection\label{def:phi}
Fix two arbitrary real numbers $\gamma_{d_n}, \gamma'_{d_n} \in \mathbb{R}$, and construct a linear map
\[  
\varphi : \mathbb{R}_{n+1}[x,y] \to \mathcal{B}_n
\]
as follows.
\begin{itemize} 
    \item \textbf{On $\mathcal{B}_n$ and $\mathcal{N}_n^{+1}$:} For any $P \in \mathcal{B}_n$ and $I \in \mathcal{N}_n^{+1}$,
    \begin{equation}\label{phi-Bn-N+}
        \varphi(P) = P, \quad \varphi(I) = 0.
    \end{equation}
    
    \item \textbf{Case 1:} If $x b_{d_n} \notin \mathcal{B}_n \oplus \mathcal{N}_n^{+1}$ and 
    $y b_{d_n} \in  \mathcal{B}_n \oplus \mathcal{N}_n^{+1} + \spn\{x b_{d_n}\}$, 
    then there exist unique $\alpha \in \mathbb{R}$ and $P_1 \in \mathcal{B}_n$ such that      $y b_{d_n} - P_1- \alpha x b_{d_n} \in \mathcal{N}_n^{+1}$. \ Define
    \begin{equation}\label{phi-not-in}
        \varphi(x b_{d_n}) = \sum_{i=1}^{d_n} \gamma_i b_i, \quad
        \varphi(y b_{d_n}) = P_1 + \alpha \varphi(x b_{d_n}).
    \end{equation}
    
    \item \textbf{Case 2:} If $x b_{d_n} \notin \mathcal{B}_n \oplus \mathcal{N}_n^{+1}$ and
    $y b_{d_n} \notin \mathcal{B}_n \oplus \mathcal{N}_n^{+1} \; + \spn\{x b_{d_n}\}$, set
    \begin{equation}\label{phi-not-not}
        \varphi(x b_{d_n}) = \sum_{i=1}^{d_n} \gamma_i b_i, \quad
        \varphi(y b_{d_n}) = \sum_{i=1}^{d_n} \gamma'_i b_i.
    \end{equation}
    
    \item \textbf{Case 3:} If $x b_{d_n} \in \mathcal{B}_n \oplus \mathcal{N}_n^{+1}$ and
    $y b_{d_n} \in \mathcal{B}_n \oplus \mathcal{N}_n^{+1}$, then there exist unique
    $P_1,P_2 \in \mathcal{B}_n$ such that
    $x b_{d_n} - P_1, \quad y b_{d_n} - P_2 \in \mathcal{N}_n^{+1}$. \ Define
    \begin{equation}\label{phi-in-in}
        \varphi(x b_{d_n}) = P_1, \quad
        \varphi(y b_{d_n}) = P_2.
    \end{equation}
    
    \item \textbf{Case 4:} If $x b_{d_n} \in \mathcal{B}_n \oplus \mathcal{N}_n^{+1}$ and
    $y b_{d_n} \notin \mathcal{B}_n \oplus \mathcal{N}_n^{+1}$, there exists a unique
    $P_1\in \mathcal{B}_n$ such that $x b_{d_n} - P_1 \in \mathcal{N}_n^{+1}$. \ Set
    \begin{equation}\label{phi-in-not}
        \varphi(x b_{d_n}) = P_1, \quad
        \varphi(y b_{d_n}) = \sum_{i=1}^{d_n} \gamma'_i b_i.
    \end{equation}
\end{itemize}

The following lemma provides an essential technical tool that will be used later.

\begin{lemme} \label{varphi(xb_{d_n}),varphi(yb_{d_n})}
Under the above notation, the following identities are satisfied for $j = 1, \dots, d_n - 1$:
\begin{align}
         &(i)  \quad \langle \varphi(x b_{d_n}), b_j \rangle_\beta = \langle b_{d_n}, x b_j \rangle_\beta, \qquad \qquad \qquad \qquad \qquad \qquad \qquad \qquad\\
         &(ii) \quad \langle \varphi(y b_{d_n}), b_j \rangle_\beta = \langle b_{d_n}, y b_j \rangle_\beta. \qquad \qquad
\end{align}
\end{lemme}

\textit{Proof}. \ Let $j = 1, \dots, d_n - 1$. \\
$(i)$ \ We first consider the case $x b_{d_n} \notin \mathcal{B}_n \oplus \mathcal{N}_n^{+1}$. \ Then  $ \varphi(x b_{d_n}) = \sum_{i=1}^{d_n} \gamma_i b_i$, so that
$$
\begin{aligned}
    \quad \langle \varphi(x b_{d_n}), b_j \rangle_\beta &= \langle \sum_{i=1}^{d_n} \gamma_i b_i,  b_j \rangle_\beta\\
    &=\sum_{i=1}^{d_n-1}\langle \gamma_i b_i,  b_j \rangle_\beta+ \langle \gamma_{d_n} b_{d_n},  b_j \rangle_\beta\\
    &=\sum_{i=1}^{d_n-1} \langle b_{d_n}, x b_i \rangle_\beta \langle
    b_i,  b_j \rangle_\beta+ \gamma_{d_n} \langle b_{d_n},  b_j \rangle_\beta\\
    &=\langle b_{d_n}, x b_j \rangle_\beta, 
\end{aligned}
$$
where the last equality follows from the orthonormality of the basis defined on page \pageref{ONB}.

Next, assume that $x b_{d_n} \in \mathcal{B}_n \oplus \mathcal{N}_n^{+1}$. \ By $(i)$ of  \eqref{C.N.3}, one has 
$$
xb_{d_n}=\sum_{i=1}^{d_n-1} \gamma_i b_i + \alpha b_{d_n} +I, \quad \text{ where }  \alpha \in \mathbb{R} \text{ and } I \in \mathcal{N}_n^{+1}
$$
Applying $\varphi$ to both sides, we get
$$
\varphi(x b_{d_n}) = \sum\limits_{i=1}^{d_n -1} \gamma_i b_i + \alpha b_{d_n}.
$$
Hence, 
$$
\begin{aligned}
    \quad \langle \varphi(x b_{d_n}), b_j \rangle_\beta &= \langle \sum\limits_{i=1}^{d_n -1} \gamma_i b_i + \alpha b_{d_n},  b_j \rangle_\beta\\
    &=\sum_{i=1}^{d_n-1} \langle b_{d_n}, x b_i \rangle_\beta \langle
    b_i,  b_j \rangle_\beta+ \alpha \langle b_{d_n},  b_j \rangle_\beta \\
    &=\langle  b_{d_n}, x b_j \rangle_\beta.
\end{aligned}
$$
$(ii)$ Assume first that $y b_{d_n} \in \mathcal{B}_n \oplus \mathcal{N}_n^{+1} + \spn\{x b_{d_n}\}$. \ By $(ii)$ of  \eqref{C.N.3}, we have the following decomposition: 
$$
yb_{d_n} = \sum\limits_{i=1}^{d_n -1} \gamma'_i b_i +\alpha b_{d_n} +\lambda( xb_{d_n} -\sum\limits_{i=1}^{d_n -1} \gamma_i b_i) +I, \qquad \text{ where } \alpha,\lambda \in \mathbb{R} \text{ and } I \in \mathcal{N}_n^{+1}.
$$
Applying the map $\varphi$, we obtain
$$
\varphi(yb_{d_n}) = \sum\limits_{i=1}^{d_n -1} \gamma'_i b_i +\alpha b_{d_n} +\lambda( \varphi(xb_{d_n}) -\sum\limits_{i=1}^{d_n -1} \gamma_i b_i).
$$
Hence,
$$
\begin{aligned}
    \quad \langle \varphi(y b_{d_n}), b_j \rangle_\beta &= \langle \sum\limits_{i=1}^{d_n -1} \gamma'_i b_i +\alpha b_{d_n} +\lambda \varphi(xb_{d_n}) -\lambda \sum\limits_{i=1}^{d_n -1} \gamma_i b_i),  b_j \rangle_\beta \\
    &=\sum_{i=1}^{d_n-1} \langle b_{d_n}, y b_i \rangle_\beta  \langle
    b_i,  b_j \rangle_\beta +  \alpha \langle b_{d_n},  b_j \rangle_\beta + \lambda \langle \varphi(xb_{d_n}),  b_j \rangle_\beta  -\lambda  \sum\limits_{i=1}^{d_n -1} \langle b_{d_n}, x b_i \rangle_\beta  \langle
    b_i,  b_j \rangle_\beta  \\
    &= \langle  b_{d_n}, y b_j \rangle_\beta + \lambda \langle  b_{d_n}, x b_j \rangle_\beta -\lambda  \langle  b_{d_n}, x b_j \rangle_\beta \\
    &=\langle  b_{d_n}, y b_j \rangle_\beta.   
\end{aligned}
$$
Finally, suppose that $y b_{d_n} \notin \mathcal{B}_n \oplus \mathcal{N}_n^{+1} \oplus \spn\{x b_{d_n}\}$. \ By (\ref{phi-not-not}) and $(\ref{phi-in-not})$, one has
$
\varphi(y b_{d_n}) = \sum_{i=1}^{d_n} \gamma'_i b_i.
$
Thus,
$$
  \langle \varphi(y b_{d_n}), b_j \rangle_\beta  = \langle \sum\limits_{i=1}^{d_n -1} \gamma_i' b_i ,  b_j \rangle_\beta
    =\sum_{i=1}^{d_n-1} \langle b_{d_n}, y b_i \rangle_\beta \langle
    b_i,  b_j \rangle_\beta 
    =\langle  b_{d_n}, y b_j \rangle_\beta.
$$
\hfill $\square$

Prior to the proof of the main theorem, we establish the following technical result.

\begin{lemme}
Let $\varphi$ be as defined above, and let $P, Q \in \mathbb{R}_n[x,y]$. \ Then the following identities hold:
\begin{align}
         &(i) \quad \langle P, Q\rangle_\beta = \langle \varphi(P), Q\rangle_\beta = \langle P, \varphi(Q)\rangle_\beta ,\qquad\label{varphi-projection} \qquad \qquad \qquad \qquad \qquad \qquad \qquad \qquad \\
        &(ii) \quad  \langle \varphi(xP), Q\rangle_\beta = \langle P, \varphi(xQ)\rangle_\beta,\label{varphi-x-selfadjoint} \qquad \qquad \qquad \qquad \\
        &(iii) \quad  \langle \varphi(yP), Q\rangle_\beta = \langle P, \varphi(yQ)\rangle_\beta,\label{varphi-y-selfadjoint} \qquad \qquad \\
        &(iv) \quad  \langle \varphi(xP), \varphi(yQ)\rangle_\beta = \langle \varphi(yP), \varphi(xQ)\rangle_\beta.\label{varphi-x-y-commutative} \qquad \qquad
\end{align}
\end{lemme}
\textit{Proof}. \ Let $P, Q \in \mathbb{R}_n[x,y]$. \ Then there exist unique elements
\[
\widetilde{P} = \sum_{i=1}^{d_n} \alpha_i b_i,
\qquad
\widetilde{Q} = \sum_{i=1}^{d_n} \lambda_i b_i
\]
in $\mathcal{B}_n$, with coefficients $\alpha_i, \lambda_i \in \mathbb{R}$ for
$i = 1, \ldots, d_n$, and unique elements $I_1, I_2 \in \mathcal{N}_n$ such that
$$
P = \widetilde{P} + I_1 = \sum_{i=1}^{d_n} \alpha_i b_i + I_1,
\qquad
Q = \widetilde{Q} + I_2 = \sum_{i=1}^{d_n} \lambda_i b_i + I_2.
$$
$(i)$ We first compute:
$$
\begin{aligned}
    \langle P, Q\rangle_\beta&=\langle \widetilde{P}+ I_1 , \widetilde{Q}+I_2 \rangle_\beta\\
    &=\langle \widetilde{P} , \widetilde{Q} \rangle_\beta+ \langle \widetilde{P} , I_2 \rangle_\beta+ \langle I_1 , \widetilde{Q} \rangle_\beta+ \langle I_1 , I_2 \rangle_\beta\\
    &=\langle \widetilde{P} , \widetilde{Q} \rangle_\beta
\end{aligned}
$$
On the other hand, using the linearity of $\varphi$ and its definition, we obtain
$$
\begin{aligned}
    \varphi(P)=\varphi(\widetilde{P}  +I)=\varphi(\widetilde{P})+\varphi(I) =\widetilde{P} \qquad \qquad 
\end{aligned}
$$ 
Similarly, $\varphi(Q)=\widetilde{Q}$. \ Consequently,
$$
\langle P, Q\rangle_\beta=\langle \varphi(P), Q\rangle_\beta=\langle P, \varphi(Q)\rangle_\beta= \langle \varphi(P), \varphi(Q)\rangle_\beta.
$$
$(ii)$ Since $P= \sum_{i=1}^{d_n} \alpha_i b_i + I_1$ and $Q = \sum_{i=1}^{d_n} \lambda_i b_i + I_2$. \ Then
\[
xP= 
\sum_{i=1}^{d_n-1} \alpha_i x b_i 
+ \alpha_{d_n} x b_{d_n} + xI_1,
\ \text{ and } \
xQ =
\sum_{i=1}^{d_n-1} \lambda_i x b_i
+ \lambda_{d_n} x b_{d_n} + xI_2.
\]
Applying $\varphi$, we obtain
$$
 \varphi(xP)= \sum_{i=1}^{d_n-1} \alpha_i x b_i+ \alpha_{d_n} \varphi(x b_{d_n}) \ \text{ and } \ \varphi(xQ)= \sum_{i=1}^{d_n-1} \lambda_i x b_i+ \lambda_{d_n} \varphi(x b_{d_n})
$$
By Proposition \ref{<xP,q>=<p,xQ>;n-1},  part $(i)$ of Lemma \ref{varphi(xb_{d_n}),varphi(yb_{d_n})}, and the symmetry of the inner product, we have
{\footnotesize
$$
\begin{aligned}
   \langle \varphi(xP), Q \rangle_\beta&= \langle  \sum_{i=1}^{d_n-1} \alpha_i x b_i+ \alpha_{d_n} \varphi(x b_{d_n}), \sum_{j=1}^{d_n-1} \lambda_j  b_j+ \lambda_{d_n} b_{d_n} + I_2 \rangle_\beta \\ 
    &= \sum_{i, j =1}^{d_n -1} \alpha_i \lambda_j \langle x b_i, b_j\rangle_\beta 
    +\lambda_{d_n}  \sum_{j =1}^{d_n -1}\alpha_i \langle x b_i, b_{d_n}\rangle_\beta 
    +\alpha_{d_n}  \sum_{i =1}^{d_n -1} \lambda_j \langle \varphi(xb_{d_n}), b_{j}\rangle_\beta
     +\alpha_{d_n} \lambda_{d_n} \langle \varphi(xb_{d_n}), b_{d_n} \rangle_\beta \\
    &= \sum_{i, j =1}^{d_n -1} \alpha_i \lambda_j \langle b_i, x b_j\rangle_\beta + \lambda_{d_n}  \sum_{j =1}^{d_n -1}\alpha_i \langle b_{d_n},x b_i \rangle_\beta + \alpha_{d_n}  \sum_{i =1}^{d_n -1} \lambda_j \langle b_{d_n}, xb_j\rangle_\beta
    +\alpha_{d_n} \lambda_{d_n} \langle b_{d_n}, \varphi(xb_{d_n}) \rangle_\beta \\
    &=  \langle \sum_{i=1}^{d_n -1} \alpha_i b_i, \sum_{j =1}^{d_n -1} \lambda_j x b_j\rangle_\beta + \lambda_{d_n}  \sum_{j =1}^{d_n -1}\alpha_i \langle_\beta \varphi(xb_{d_n}),b_i \rangle_\beta     
    +\langle \alpha_{d_n} b_{d_n}, \sum_{i =1}^{d_n -1} \lambda_j xb_j\rangle_\beta
    +\alpha_{d_n} \lambda_{d_n} \langle b_{d_n}, \varphi(xb_{d_n}) \rangle_\beta\\
    &= \langle \sum_{i=1}^{d_n -1} \alpha_i b_i, \sum_{j =1}^{d_n -1} \lambda_j x b_j\rangle_\beta +    \langle \sum_{j =1}^{d_n -1}\alpha_i bi , \lambda_{d_n}\varphi(xb_{d_n} \rangle_\beta + \langle \alpha_{d_n} b_{d_n}, \sum_{i =1}^{d_n -1} \lambda_j xb_j\rangle_\beta
    +\alpha_{d_n} \lambda_{d_n} \langle b_{d_n}, \varphi(xb_{d_n}) \rangle_\beta\\
    &= \langle \sum_{i=1}^{d_n -1} \alpha_i b_i + \alpha_{d_n} b_{d_n} , \sum_{j =1}^{d_n -1} \lambda_j x b_j + \lambda_{d_n} \varphi(xb_{d_n}) \rangle_\beta \\ 
    &= \langle P, \varphi(xQ) \rangle_\beta. 
\end{aligned}
$$
}
$(iii)$ \ The proof is analogous to that of $(ii)$. \\
$(iv)$ \ First, observe that for any $S \in \mathbb{R}_{n-1}[x, y]$,
    $$
    xS -\varphi(xS)  \in \mathcal{N}_n, \mbox{ and } \ yS-\varphi(yS) \in \mathcal{N}_n; \qquad \qquad     $$
    then  
    $$yxS-y\varphi(xS) \in \mathcal{N}_n^+, \mbox{ and } \ xyS -x\varphi(yS) \in \mathcal{N}^+_n.$$
    Thus,
    $$x\varphi(yS) -y\varphi(xS) \in \mathcal{N}^+_n.$$
    By the definition of $\varphi$ on $\mathcal{N}^+_n$, we obtain
    \begin{equation}\label{Proof-lem-sym-xS,yS}
    \varphi(x\varphi(yS)) = \varphi(y\varphi(xS)), \qquad \text{ for every } S \in \mathbb{R}_{n-1}[x,y].  
    \end{equation}
    Using \eqref{varphi-x-selfadjoint}, \eqref{varphi-y-selfadjoint} and \eqref{Proof-lem-sym-xS,yS}, we obtain
    \begin{equation*}
\langle \varphi(y b_{d_n}), \varphi(xS)\rangle_\beta 
= \langle  b_{d_n}, \varphi(y\varphi(xS)) \rangle_\beta 
= \langle  b_{d_n}, \varphi(x\varphi(yS)) \rangle_\beta
= \langle \varphi(x b_{d_n}),  \varphi(yS)\rangle_\beta. 
    \end{equation*}
    Consequently, 
    \begin{equation}\label{Proof-lem-sym-xd_n,yH}
        \langle \varphi(xb_{d_n}), yS\rangle_\beta = \langle \varphi(y b_{d_n}), xS\rangle_\beta, \qquad \text{ for every } S \in \mathbb{R}_{n-1}[x,y].
    \end{equation}
  \begin{comment}
         $$
         \langle Q, \varphi(xS)\rangle_n=\langle Q, \varphi(P+I)\rangle_n=\langle Q, \varphi(P)+\varphi(I)\rangle_n=\langle Q, P \rangle_n=\langle Q, P+I \rangle_n=\langle Q,xS \rangle_n
         $$
  Where $xS=P+I \in \mathbb{R}_n[x,y]$
  \end{comment}   
Since 
$$
 \varphi(xP)= \sum_{i=1}^{d_n-1} \alpha_i x b_i+ \alpha_{d_n} \varphi(x b_{d_n}) \ \text{ and } \ \varphi(yQ)= \sum_{i=1}^{d_n-1} \lambda_i y b_i+ \lambda_{d_n} \varphi(y b_{d_n})
$$ 
%Using \eqref{<xP,q>=<p,xQ>;n-1},%
Using \eqref{Proof-lem-sym-xd_n,yH} and the symmetry of the inner product, we obtain 
    \begin{equation*}
        \begin{aligned}
    \langle \varphi(xP), \varphi(yQ)\rangle_\beta
    &= \sum_{i, j =1}^{d_n -1} \alpha_i \lambda_j \langle x b_i, y b_j\rangle_\beta 
    +\lambda_{d_n}  \sum_{i =1}^{d_n -1} \alpha_i \langle x b_i, \varphi(yb_{d_n})\rangle_\beta+\alpha_{d_n}  \sum_{j =1}^{d_n -1} \lambda_j \langle \varphi(xb_{d_n}), y b_j\rangle_\beta 
    \\
    &\ +\alpha_{d_n} \lambda_{d_n} \langle \varphi(xb_{d_n}), \varphi(yb_{d_n})\rangle_\beta \\
    &=\sum_{i, j =1}^{d_n -1} \alpha_i \lambda_j \langle y b_i, x b_j\rangle_\beta +\lambda_{d_n}  \sum_{i =1}^{d_n -1} \alpha_i \langle y b_i, \varphi(xb_{d_n})\rangle_\beta+ \alpha_{d_n}  \sum_{j =1}^{d_n -1} \lambda_j \langle \varphi(yb_{d_n}), x b_j\rangle_\beta\\
    &\ +\alpha_{d_n} \lambda_{d_n} \langle \varphi(yb_{d_n}), \varphi(xb_{d_n})\rangle_\beta \\
    &= \langle  \sum_{i=1}^{d_n -1}
    \alpha_i y b_i, \sum_{j =1}^{d_n -1}\lambda_i x b_j\rangle_\beta+ \langle \sum_{i =1}^{d_n -1} \alpha_i y b_i, \lambda_{d_n} \varphi(xb_{d_n})\rangle_\beta +   \langle \alpha_{d_n} \varphi(yb_{d_n}), \sum_{j =1}^{d_n -1} \lambda_j  x b_j\rangle_\beta \\
    &\ +  \langle \alpha_{d_n}\varphi(yb_{d_n}), \lambda_{d_n} \varphi(xb_{d_n})\rangle_\beta\\
    &=\langle \varphi(yP), \varphi(xQ)\rangle_\beta
        \end{aligned}
    \end{equation*}
    This completes the proof.
\hfill $\square$

The following result describes fundamental properties of the support of a representing measure, whenever such a measure exists.
\begin{proposition}
    Let $\mu$ be a representing measure of a given truncated moment sequence $\beta^{(n)} \equiv \{ \beta_{ij}\}_{i, j \in \mathbb{Z}_+; i+j\leq 2n}$. \ Let $\mathcal{N}_n$  and $H_n$ be defined as in \eqref{null space} and \eqref{quotient space}, respectively. \ For $P \in \mathbb{R}[x, y]$, define its zero set by $Z(P) := \{ (x, y) \in \mathbb{R}^2 \mid P(x, y) =0\}$. \ Then the following statements hold:
    \begin{align}
        &(i) \qquad \supp~\mu \subset \bigcap_{P \in \mathcal{N}_n} Z(P). \hspace{8cm} \label{supp~mu--subset--Z(P)}\\
        &(ii) \qquad \dim H_n \leq \card~\supp~\mu. \label{dim~H_n=< cardsupp~mu}
    \end{align}
\end{proposition}

\textit{Proof}. 
\begin{itemize}
    \item[$(i)$] \ Let $(x, y) \in \supp~\mu$ and $P\,=\sum_{i+j \le n} p_{ij}\, x^{i}\, y^{j} \in \mathcal{N}_n $. \ Then
    $$
    \begin{aligned}
       & \ \langle P, P\rangle_\beta=0
       &\Longleftrightarrow & \  \sum_{i+j \le n} \sum_{h+k \le n} p_{ij}\, q_{hk}\, \beta_{i+h,\, j+k}=0, \\
      & & \Longleftrightarrow & \ \sum_{i+j \le n} \sum_{h+k \le n} p_{ij}\, q_{hk}\,  \int_{\supp~\mu} x^{i+h}\, y^{j+k}\, d\mu =0, \\
       && \Longleftrightarrow & \ \int_{\supp~\mu} P^2 \, d\mu=0
    \end{aligned}
    $$
    Thus $P_{\mid \supp~\mu} =0$, 
     and consequently  $\supp~\mu \subset Z(P)$.
    \item[$(ii)$] \ We now use an idea that goes back to \cite{Laurent2009}.
    When $\card~\supp~\mu$ is infinite, the inequality holds trivially. \ For finite support, let
    $$
    \mu =\sum_{i=1}^r \lambda_i \delta_{(x_i, y_i)} 
    $$ 
    where $r\in \mathbb{Z}_+$, $\lambda_1, \ldots, \lambda_r >0$, and $(x_1, y_1), \ldots, (x_r, y_r) \in \mathbb{R}^2$.
    Define the vectors
    $$\zeta_{(x_i, y_i)} = (1, x_i, y_i, x_i^2, x_i y_i, y_i^2, \ldots, x_i^n, x_i^{n-1}y_i, \ldots, y_i^n)^T \qquad \text{ for } i=1, \ldots ,r.$$
    The moment matrix decomposes as
    $$
    M(n) = \sum\limits_{i=1}^r \lambda_i \zeta_{(x_i, y_i)} (\zeta_{(x_i, y_i)})^T.
    $$
    By Proposition\eqref{dim H_n = rank M(n)}, we conclude that
    $$
    \dim H_n = rank~M(n) \leq r = \card~\supp~\mu.
    $$
   \hfill $\square$
\end{itemize}

We are now in a position to present the main theorem, which characterizes exactly when a positive quasi-flat truncated moment sequence has a representing measure.

\begin{theoreme}\label{Th-quasi-flat}$(${\bf Main Theorem}$)$    Let $\beta^{(n)} \equiv \{ \beta_{ij}\}_{i, j \in \mathbb{Z}_+; i+j\leq 2n}$ be a quasi-flat sequence, and let $\mathcal{B}_n$ and $\mathcal{N}_n^{+1}$ be defined as above. \ Then $\beta^{(n)}$ admits a representing measure if and only if \eqref{C.N.1}, \eqref{C.N.2} and \eqref{C.N.3} are satisfied.\\
     Moreover, when these conditions are satisfied, a minimal representing measure exists and is precisely \(d_n\)-atomic.
\end{theoreme}
\textit{Proof}.
Define linear operators on the quotient space $\mathcal{H}_n$ by
$$
\begin{array}{ccc}
\tau_x: \mathcal{H}_n  & \longrightarrow{} &\mathcal{H}_n \\
\;\;\;\;\;\;\;\;\;\;\; P+\mathcal{N}_n& \longmapsto &  \varphi(xP)+\mathcal{N}_n
\end{array} \ \qquad
\begin{array}{ccc}
\tau_y: \mathcal{H}_n  & \longrightarrow{} &\mathcal{H}_n \\
\;\;\;\;\;\;\;\;\;\;\; P+\mathcal{N}_n& \longmapsto &  \varphi(yP)+\mathcal{N}_n
\end{array}
$$
where $\varphi$ is the linear map constructed on page~\pageref{def:phi}. Also, recall that the construction of $\varphi$ was predicated on the validity of the three conditions (C.N.1), (C.N.2) and (C.N.3). \\ 
These operators are well-defined. \ Indeed, let $P_1,P_2\in \mathbb{R}_n[x,y]$ be  such that
$P_1+\mathcal{N}_n = P_2+\mathcal{N}_n.$
\ Then $P_1-P_2\in \mathcal{N}_n$. \ Set $I:=P_1-P_2$. \ By linearity of $\varphi$, we obtain
\[
\varphi(xP_1)-\varphi(xP_2)=\varphi\bigl(x(P_1-P_2)\bigr)=\varphi(xI).
\]
Since $I\in \mathcal{N}_n$, we have $xI\in \mathcal{N}_n^{+1}$, and by the definition of $\varphi$,
$\varphi(xI)=0$. \ Therefore,
$$
\varphi(xP_1)+\mathcal{N}_n=\varphi(xP_2)+\mathcal{N}_n,
$$
The same reasoning applies to $\tau_y$, and therefore both operators are well-defined.

We now show that the operators $\tau_x$, and $\tau_y$ are self-adjoint. \ Let $P,Q \in \mathbb{R}_n[x,y]$. \ Then
$$
\begin{aligned}    
\langle \tau_x(P +\mathcal{N}_n), Q+\mathcal{N}_n\rangle_\beta 
&= \langle \varphi(xP) +\mathcal{N}_n , Q+\mathcal{N}_n\rangle_\beta \\
&= \langle \varphi(xP) , Q \rangle_\beta\\
&= \langle P , \varphi(xQ) \rangle_\beta \qquad \qquad \text{ (by } \eqref{varphi-x-selfadjoint})\\
&= \langle P +\mathcal{N}_n,  \tau_x(Q+\mathcal{N}_n)\rangle_\beta,
\end{aligned} 
$$
Thus, $\tau_x$ is self-adjoint. \ An identical argument shows that $\tau_y$ is also self-adjoint.

Furthermore, $\tau_x$ and $\tau_y$ commute. \ To this aim, let
$P,Q \in \mathbb{R}_n[x,y]$, we compute
$$
\begin{aligned}    
\langle \tau_x\tau_y(P +\mathcal{N}_n), Q+\mathcal{N}_n\rangle_\beta 
&= \langle \tau_y(P +\mathcal{N}_n),  \tau_x(Q+\mathcal{N}_n)\rangle_\beta \\
&= \langle \varphi(yP)+\mathcal{N}_n , \varphi(xQ)+\mathcal{N}_n \rangle_\beta\\
&= \langle \varphi(yP) , \varphi(xQ) \rangle_\beta\\
&= \langle \varphi(xP) ,  \varphi(yQ)\rangle_\beta \qquad \qquad \text{ (by } \eqref{varphi-x-y-commutative})\\
&=\langle \tau_x(P+\mathcal{N}_n) ,  \tau_y(Q+\mathcal{N}_n)\rangle_\beta\\
&=\langle \tau_y\tau_x(P+\mathcal{N}_n) ,   Q+\mathcal{N}_n\rangle_\beta
\end{aligned} 
$$
Let $\mathcal{B}(\mathbb{R}^2)$ denote the Borel $\sigma$--algebra of $\mathbb{R}^2$, and let $\mathcal{P}(\mathcal{H}_n)$ be the set of all orthogonal projections on $\mathcal{H}_n$. \ Since $(\tau_x, \tau_y)$ is a pair of commuting self-adjoint operators on $\mathcal{H}_n$, there exists a unique joint spectral measure
$E: \mathcal{B}(\mathbb{R}^2) \to \mathcal{P}(\mathcal{H}_n)$
 such that
$$
\tau_x^i \tau_y^j = \int_{\mathbb{R}^2} x^i y^j dE \qquad \text{ for } i, j \in \mathbb{Z}_+.
$$
Define a positive Borel measure $\mu$ on $\mathcal{B}(\mathbb{R}^2) $ by
$$
\mu(.) := \langle E(.) (1 +\mathcal{N}_n), 1 +\mathcal{N}_n \rangle_\beta.
$$
Then, for any $i, j \in \mathbb{Z}_+$, we compute 
\begin{equation*}\begin{aligned}
    \beta_{ij} &= \langle x^i, y^j \rangle_\beta \\ 
    &= \langle x^i +\mathcal{N}_n, y^j +\mathcal{N}_n\rangle_\beta\\
    &= \langle \tau_x^i(1 +\mathcal{N}_n), \tau_y^j(1 +\mathcal{N}_n)\rangle_\beta\\
    &= \langle \tau_y^j \tau_x^i(1 +\mathcal{N}_n), 1 +\mathcal{N}_n\rangle_\beta\\
    &= \langle \int_{\mathbb{R}^2} x^i y^j dE (1 +\mathcal{N}_n), 1 +\mathcal{N}_n\rangle_\beta\\
    &=  \int_{\mathbb{R}^2} x^i y^j \langle dE (1 +\mathcal{N}_n), 1 +\mathcal{N}_n\rangle_\beta\\
    &= \int_{\mathbb{R}^2} x^i y^j d\mu.
\end{aligned}
\end{equation*}
Consequently, $\mu$ is a representing measure of $\beta^{(n)}$.

We now prove that $\mu$ has exactly $d_n$ atoms, and is therefore minimal by \eqref{dim~H_n=< cardsupp~mu}. \ Clearly,
$$\mathcal{A} \equiv \mathbb{R}[\tau_x, \tau_y] := \{ P(\tau_x, \tau_y) := \sum\limits_{i+j=0}^{d} p_{ij} \tau_x^i \tau_y^j \quad \text{ with } P(x, y) = \sum\limits_{i+j=0}^{d} p_{ij} x^i y^j \in \mathbb{R}[x, y]\}$$
is a real algebra of commuting self-adjoint operators acting on the finite-dimensional  Hilbert space $\mathcal{H}_n$.
\ Then
$$
r:= \dim \mathcal{A} \ \leq \ d_n := \dim \mathcal{H}_n.
$$
Thus, $\mathcal{A}$ has exactly $r$ distinct characters, which we denote by  $\chi_1, \chi_2, \ldots, \chi_r$. \ The joint spectrum of the operators $(\tau_x, \tau_y)$ is then given by
$$
\sigma(\tau_x, \tau_y) = \{ (\chi_i(\tau_x), \chi_i(\tau_y)) \ : \ i=1, \ldots, r \}.
$$
We claim that $\card \sigma(\tau_x, \tau_y) = r:= \dim \mathcal{A}$. \ Suppose, for contradiction, that this is not the case. \ Then we would have  
$\chi_i(\tau_x, \tau_y) = \chi_j (\tau_x, \tau_y)$ for some $i \neq j$, which implies that
$$
\chi_i(P(\tau_x, \tau_y) ) = \sum\limits_{i+j=0}^{d} p_{ij} \ \chi_i(\tau^i_x \tau^j_y) 
= \sum\limits_{i+j=0}^{d} p_{ij} \ \chi_j(\tau^i_x \tau^j_y)  = \chi_j(P(\tau_x, \tau_y) )$$
 for all $P(\tau_x, \tau_y) = \sum\limits_{i+j=0}^{d} p_{ij} \tau_x^i \tau_y^j \in \mathcal{A}$.
This yields $\chi_i = \chi_j$, which is a contradiction.

Since $\supp\ \mu = \sigma(\tau_x, \tau_y)$, 
it follows that $\card \ \supp(\mu) = r \leq d_n$.
Combining this with the inequality $d_n \leq \card \supp \mu$ from \eqref{dim~H_n=< cardsupp~mu}, we conclude that $\card \supp \mu = d_n$.
\ Therefore, the measure $\mu$ is minimal and $d_n$-atomic, as desired.
\hfill $\square$
\begin{comment}

\section{Generalizations to Several Variables}

\end{comment}

\medskip
We conclude by presenting an algorithm to construct the spaces
$\mathcal B_\ell$ and $\mathcal N_\ell$ for  $l=0,\dots,n$. \ The procedure is based on a
Gram--Schmidt-type orthogonalization of the ordered monomial basis of
$\mathbb{R}_\ell[x,y]$ with respect to the bilinear form
$\langle\cdot,\cdot\rangle_\beta$. \ This algorithm provides a constructive
framework for simultaneously obtaining an orthonormal basis of
$\mathcal B_\ell$ and generators of the null space $\mathcal N_\ell$, and thus offers a practical tool to check certain necessary conditions for a sequence to be a moment
sequence.

\bigskip \medskip
\noindent
\textbf{A Gram–Schmidt-Type Algorithm for $\mathcal B_\ell$ and $\mathcal N_\ell$, $l=0,\dots,n$}.

\medskip
\noindent
\textbf{Step 0: Ordering of monomials.}
Consider the canonical basis of $\mathbb{R}_n[x,y]$ ordered lexicographically as
\[
1,\; x\, ,\; y \; x^2 ,\; xy \, ,\; y^2,\;\ldots ,\; x^n,\ldots,y^n.
\]
For each $(i,j)\in\mathbb Z_+^2$ with $i+j\le n$, we write $v_s:=x^iy^j$, where 
\(
s=\frac{(i+j)(i+j+1)}{2}+j+1,
\) is the corresponding position of $x^iy^j$ in lexicographic order. \ The family $\{v_s\}_{s=1}^{m(n)}$ forms an ordered basis of $\mathbb R_n[x,y]$, where 
\[
m(l):=\dim\mathbb R_\ell[x,y]=\frac{(l+1)(l+2)}{2}, \qquad 0\le \ell\le n.
\]

\medskip
\noindent
\textbf{Step 1: Initialization.}
Set $u_1:=v_1$.
\begin{itemize}
  \item If $\langle u_1,u_1\rangle_\beta=0$, define $I_1:=u_1$ and set
  \[
  B_1:=\emptyset, \qquad \mathcal{N}_1:=\{I_1\}.
  \]
  \item If $\langle u_1,u_1\rangle_\beta\neq 0$, define $ b_1:=\frac{u_1}{\|u_1\|_\beta}$ and set
  $$
  B_1:=\{b_1\}, \qquad \mathcal{N}_1:=\emptyset,
  $$
\end{itemize}

\medskip
\noindent
\textbf{Step 2: Inductive construction.}
Assume that for some $s\ge 2$ the sets
\[
B_{s-1}=\{b_1,\dots,b_{|B_{s-1}|}\},
\qquad
N_{s-1}=\{I_1,\dots,I_{|N_{s-1}|}\}
\]
have already been constructed. \ Define
\[
u_s:=v_s-\sum_{i=1}^{|B_{s-1}|}\langle v_s,b_i\rangle_\beta\, b_i.
\]

\begin{itemize}
  \item If $\langle u_s,u_s\rangle_\beta=0$, define
  $I_{|N_{s-1}|+1}:=u_s$ and set
  $$
  B_s:=B_{s-1}, \qquad
  N_s:=N_{s-1}\cup\{I_{|N_{s-1}|+1}\}.
  $$
  \item If $\langle u_s,u_s\rangle_\beta\neq 0$, define $b_{|B_{s-1}|+1}:=\frac{u_s}{\|u_s\|_\beta}$  and set
  $$
  B_s:=B_{s-1}\cup\{b_{|B_{s-1}|+1}\}, \qquad
  N_s:=N_{s-1}.
  $$
\end{itemize}

\medskip
\noindent
\textbf{Step 3: Definition of $\mathcal B_\ell$ and $\mathcal N_\ell$.}
For each $l=0,\dots,n$, after $m(l)$ steps of the procedure, define
$$
\mathcal B_\ell:=\operatorname{span} B_{m(l)}, \qquad
\mathcal N_\ell:=\operatorname{span} N_{m(l)}.
$$

\begin{remarque}
The first vector $u_1 = v_1 = 1$ is always nonzero with respect to
$\langle \cdot, \cdot \rangle_\beta$, ensuring that the algorithm begins
with a well-defined normalized vector in $B_1$.
\end{remarque}

We present below a simple example demonstrating the use of this algorithm.
\begin{exemple} \ We illustrate the above algorithm in the case $n=3$. \ Consider the truncated moment matrix
$$
M(3)=
\begin{pmatrix}
6 & 0 & 0 & 8 & 2 & 4 & -6 & -4 & 0 & 0 \\
0 & 8 & 2 & -6 & -4 & 0 & 20 & 8 & 6 & 2 \\
0 & 2 & 4 & -4 & 0 & 0 & 8 & 6 & 2 & 4 \\
8 & -6 & -4 & 20 & 8 & 6 & -30 & -16 & -6 & -4 \\
2 & -4 & 0 & 8 & 6 & 2 & -16 & -6 & -4 & 0 \\
4 & 0 & 0 & 6 & 2 & 4 & -6 & -4 & 0 & 0 \\
-6 & 20 & 8 & -30 & -16 & -6 & 68 & 32 & 18 & 8 \\
-4 & 8 & 6 & -16 & -6 & -4 & 32 & 18 & 8 & 6 \\
0 & 6 & 2 & -6 & -4 & 0 & 18 & 8 & 6 & 2 \\
0 & 2 & 4 & -4 & 0 & 0 & 8 & 6 & 2 & 4
\end{pmatrix}\,
$$
Since $\dim \mathbb R_3[x,y]=m(3)=10$, the procedure consists of $10$ steps, corresponding to the ordered monomial basis
$$
v_s=x^iy^j, \quad \text{ where }  \quad s=\frac{(i+j)(i+j+1)}{2}+j+1, \quad \text{ for }  \quad i+j\le 3
$$
\noindent\textbf{Step $s=1$.}
We set $u_1=v_1=1$. \ Then
$\langle u_1,u_1\rangle_\beta= 6 \neq 0,$
hence we define $
b_1:=\frac{u_1}{\|u_1\|_\beta}=\frac{\sqrt{6}}{6}$. \ Therefore,
$$
B_1=\{b_1\}, \qquad \mathcal{N}_1=\emptyset.
$$
\noindent\textbf{Step $s=2$.}
\ We compute $ u_2=v_2-\langle v_2,b_1\rangle_\beta\, b_1=x.$
\ Then $
\langle u_2,u_2\rangle_\beta= 8 \neq 0,$
so we define $b_2:=\frac{u_2}{\|u_2\|_\beta} =\frac{\sqrt{2}}{4}x.$
\ Thus,
$$
B_2=B_1\cup\{b_2\}, \qquad N_2=\mathcal{N}_1.
$$
\noindent\textbf{Step $s=3$.}
\ We compute $u_3=v_3-\sum_{i=1}^{2}\langle v_3,b_i\rangle_\beta\, b_i
= -\frac{1}{4}x + y.$
\ Then $\langle u_3,u_3\rangle_\beta \neq 0,$
hence $b_3:=\frac{u_3}{\|u_3\|_\beta}
= \frac{\sqrt{14}}{28}(-x+4y)$.
\ Thus,
$$
B_3=B_2\cup\{b_3\}, \qquad N_3=N_2.
$$
\noindent\textbf{Step $s=4$.}
\ We compute $u_4=v_4-\sum_{i=1}^{3}\langle v_4,b_i\rangle_\beta\, b_i
= -\frac{4}{3} + \frac{4}{7}x + \frac{5}{7}y + x^2$.
\ Then $
\langle u_4,u_4\rangle_\beta \neq 0,$
and we define $
b_4:=\frac{u_4}{\|u_4\|_\beta}
= \frac{\sqrt{21}}{168}(-28+12x+15y+ 21x^2 )$.
\ Thus,
$$
B_4=B_3\cup\{b_4\}, \qquad N_4=N_3.
$$
\noindent\textbf{Step $s=5$.}
We compute $u_5=v_5-\sum_{i=1}^{4}\langle v_5,b_i\rangle_\beta\, b_i
= 1 - y - x^2 + xy$.
\ Then $
\langle u_5,u_5\rangle_\beta = 0,$
so we define $
I_1:=u_5.$
\ Thus,
$$
B_5=B_4, \qquad N_5=N_4\cup\{I_1\}.
$$
\noindent\textbf{Step $s=6$.}
\ We compute $u_6=v_6-\sum_{i=1}^{4}\langle v_6,b_i\rangle_\beta\, b_i
= -\frac{3}{8} - \frac{1}{8}x - \frac{5}{32}y - \frac{7}{32}x^2 + y^2.$ Then $
\langle u_6,u_6\rangle_\beta \neq 0,$
and we define $
b_5:=\frac{u_6}{\|u_6\|_\beta}
=\frac{\sqrt{19}}{152}(-12-4x-5y-7x^2+32y^2)$.
\ Thus,
$$
B_6=B_5\cup\{b_5\}, \qquad N_6=N_5.
$$
\noindent\textbf{Step $s=7$.}
We compute $u_7=v_7-\sum_{i=1}^{5}\langle v_7,b_i\rangle_\beta\, b_i
= -\frac{27}{19}
-\frac{28}{19}x
+\frac{3}{19}y
+\frac{27}{19}x^2
+\frac{15}{19}y^2
+x^3$.
\ Then $\langle u_7,u_7\rangle_\beta \neq 0,$
and we define $
b_6:=\frac{u_7}{\|u_7\|_\beta}
=\frac{\sqrt{38}}{114}(-27-28x+3y+27x^2+15y^2+19x^3)$.
\ Thus,
$$
B_7=B_6\cup\{b_6\}, \qquad N_7=N_6.
$$
\noindent\textbf{Step $s=8$.}
We compute $u_8 = 1 + x - y - x^2 - x^3 + x^2y$.
Then $
\langle u_8,u_8\rangle_\beta = 0,$ so we define $I_2:=u_8$. \ Thus,
$$
B_8=B_7, \qquad N_8=N_7\cup\{I_2\}.
$$
\noindent\textbf{Step $s=9$.}
We compute $u_9 = 1 + x - x^2 - y^2 - x^3 + xy^2$.
\ Then $ \langle u_9,u_9\rangle_\beta = 0$,
so we define $I_3:=u_9$.
\ Thus,
$$
B_9=B_8, \qquad N_9=N_8\cup\{I_3\}.
$$
\noindent\textbf{Step $s=10$.}
We compute $u_{10} = -y + y^3$. \ Then $\langle u_{10},u_{10}\rangle_\beta = 0,$
so we define $I_4:=u_{10}$.
\ Thus,
$$
B_{10}=B_9, \qquad N_{10}=N_9\cup\{I_4\}.
$$
Consequently, we obtain
$$
\mathbb R_3[x,y]=\mathcal B_3 \oplus \mathcal N_3,
$$
where
$$
\begin{aligned}
\mathcal B_3
= \operatorname{span}&\left\{
\frac{\sqrt{6}}{6},\,
\frac{\sqrt{2}}{4}x,\,
\frac{\sqrt{14}}{28}(-x+4y),\, \right.
\frac{\sqrt{21}}{168}(-28+12x+15y+21x^2),\,\\
&\qquad
\frac{\sqrt{19}}{152}(-12-4x-5y-7x^2+32y^2),\,\left.
\frac{\sqrt{38}}{114}(-27-28x+3y+27x^2+15y^2+19x^3)
\right\}.
\end{aligned}
$$
and
$$
\mathcal N_3=\operatorname{span}\{1 - y - x^2 + xy,\, 1 + x - y - x^2 - x^3 + x^2y,\, 1 + x - x^2 - y^2 - x^3 + xy^2,\, -y + y^3\}.
$$
\end{exemple}

Theorem \ref{Th-quasi-flat} is particularly useful as it provides a simple numerical criterion to determine whether a finite sequence admits a representing measure. 

In the next example, we illustrate how our main theorem applies to a concrete situation.

\begin{exemple}
Let 
$$
M(2) =
\begin{pmatrix}
5 & 0 & 5 & 10 & -10 & 15 \\
0 & 10 & -10 & 0 & 10 & -20 \\
5 & -10 & 15 & 10 & -20 & 35 \\
10 & 0 & 10 & 34 & -34 & 44 \\
-10 & 10 & -20 & -34 & 44 & -64 \\
15 & -20 & 35 & 44 & -64 & 99
\end{pmatrix}.
$$
$M(2)$ is  positive semidefinite, and hence the positivity condition \eqref{C.N.1} holds. \ Moreover,
$$
\operatorname{rank} M(2) = 3, 
\qquad 
\operatorname{rank} M(1) = 2,
$$
so the quasi-flatness condition is satisfied.\\
We now use our $6$--step algorithm to construct a decomposition of $\mathbb{R}_2[x,y]$ using the ordered monomial basis
$$
v_s=x^iy^j, \quad \text{ where }  \quad s=\frac{(i+j)(i+j+1)}{2}+j+1, \quad \text{ for }  \quad i+j\le 2
$$
\noindent\textbf{Step $s=1$.}
We set $u_1=v_1=1$. \ Then
$\langle u_1,u_1\rangle_\beta=\langle 1,1\rangle_\beta=5\neq 0$,
hence we define
$b_1:=\frac{u_1}{\|u_1\|_\beta}=\frac{\sqrt{5}}{5}$.
\ Therefore,
$$
B_1=\left\{b_1\right\},
\qquad
\mathcal{N}_1=\emptyset.
$$
\noindent\textbf{Step $s=2$.}
\ We compute $u_2=v_2-\langle v_2,b_1 \rangle_\beta \, b_1=x.$
\ A direct calculation gives
$
\langle u_2,u_2\rangle_\beta=10\neq 0,$
so we define
$b_2:=\frac{u_2}{\|u_2\|_\beta}=\frac{\sqrt{10}}{10}x$.
\ Thus,
$$
B_2=B_1\cup\left\{b_2\right\},
\qquad
N_2=\emptyset.
$$
\noindent\textbf{Step $s=3$.}
We set $u_3=v_3-\sum_{i=1}^{
2}\langle v_3,b_i\rangle_\beta\, b_i=-1+x+y.$
\ Then $\langle u_3,u_3\rangle_\beta= 0,$
and we define $
I_1:=u_3.$
\ Hence,
$$
B_3=B_2, 
\qquad
N_3=\left\{I_1\right\}.
$$
\noindent\textbf{Step $s=4$.}
We compute $u_4=v_4-\sum_{i=1}^{2}\langle v_4,b_i\rangle_\beta\, b_i=-2+x^2.$
A direct computation yields $\langle u_4,u_4\rangle_\beta=14\neq 0$.
\ Therefore, we define $b_3:=\frac{u_4}{\|u_4\|_\beta}
=\frac{\sqrt{14}}{14}\,(x^2-2)$.
\ Consequently,
$$
B_4=B_3\cup\left\{
b_{3}
\right\},
\qquad
N_4=N_3.
$$
\noindent\textbf{Step $s=5$.}
We define $u_5=v_5-\sum_{i=1}^{3}\langle v_5,b_i\rangle_\beta\, b_i=-x+x^2+xy.$
In this case, one obtains
$\langle u_5,u_5\rangle_\beta=0$;
hence $u_5$ belongs to the null space. \ We set
$I_2:=u_5,$
and obtain
$$
B_5=B_4,
\qquad
N_5=N_4\cup\{I_2\}.
$$
\noindent\textbf{Step $s=6$.}
Similarly, we compute
$u_6=v_6-\sum_{i=1}^{3}\langle v_6,b_i\rangle_\beta\, b_i=-1+2x-x^2+y^2,$ 
and we find $\langle u_6,u_6\rangle_\beta=0$. 
\ Thus, we define $I_3:=u_6,$
which gives
$$
B_6=B_5,
\qquad
N_6=N_5\cup\{I_3\}.
$$
After $6$ steps, we obtain the direct sum decomposition
$$
\mathbb R_2[x,y]= \mathcal B_2\oplus \mathcal N_2,
$$
where
$$
\mathcal B_2=\operatorname{span}\left\{
\frac{\sqrt{5}}{5},
\frac{\sqrt{10}}{10}x,
\frac{\sqrt{14}}{14}(x^2-2)
\right\},
$$
and
$$
\mathcal N_2=\operatorname{span}\left\{
-1+x+y,
-x+x^2+xy,
-1+2x-x^2+y^2
\right\}.
$$
Next, we compute the extended null space
$$
\mathcal{N}_2^{+1} = \mathcal{N}_2 + x\mathcal{N}_2 + y\mathcal{N}_2.
$$
After simplification, we obtain
$$
\begin{aligned}
\mathcal N_2^{+1} 
&= \operatorname{span}\left\{
-1+x+y,\,\,\,
-x+x^2+xy, \,\,\,
-1+2x-x^2+y^2, \,\, \,-x^2+x^3+x^2y, \,\,\, \right.\\
&\qquad \qquad \left.
-x+2x^2-x^3+xy^2, \,\,\,
-y+2xy-x^2y+y^3
\right\}.
\end{aligned}
$$
We observe that
$$
\mathcal N_2^{+1} \cap \mathbb R_2[x,y]= \mathcal N_2 
$$
Hence, 
$$
\mathcal B_2 \cap \mathcal{N}_2^{+1} = \{0_{\mathbb{R}_2[x,y]}\}, \qquad 
$$
which verifies the Extended Null Space Condition \eqref{C.N.2}.\\
Finally, we check condition \eqref{C.N.3}. \ One computes
$$xb_3=-\frac{\sqrt{14}}{7} x +\frac{\sqrt{14}}{14}x^3  \qquad \text{ and} \qquad y b_3= -\frac{\sqrt{14}}{7} y +\frac{\sqrt{14}}{14}x^2 y$$  
A direct computation gives
$$
\Gamma_x=\frac{\sqrt{14}}{10}x
\qquad\text{and} \qquad
\Gamma_y =- \frac{\sqrt{14}}{10}x
$$
It follows that
$$
xb_3 - \Gamma_x
=\frac{- 17\sqrt{14}}{70}x +\frac{\sqrt{14}}{14}x^3 \qquad\text{and} \qquad
yb_3 -\Gamma_y =\frac{\sqrt{14}}{10}x-\frac{\sqrt{14}}{7}y+\frac{\sqrt{14}}{14}x^2y
$$
We observe that $xb_3 \notin \mathcal B_2+
\mathcal{N}_2^{+1}$. \ Hence condition (i) in \eqref{C.N.3} is satisfied. \ Furthermore, one can verify that
$$
y b_3=  -xb_3 + b_3 - \frac{\sqrt{14}}{7} I_1+  \frac{\sqrt{14}}{14} I_4 \in \spn\{x b_3\} + \mathcal{B}_2 + \mathcal{N}_2^{+1} 
$$
and
$$
y b_3 -\Gamma_y=b_3 - (x b_{3}-\Gamma_x)- \frac{\sqrt{14}}{7} I_1+  \frac{\sqrt{14}}{14} I_4 \in \spn\{b_{3},\, x b_{3}-\Gamma_x\} + \mathcal{N}_2^{+1},
$$
where $I_1=-1+x+y$ and $I_4=-x^2+x^3+x^2y$.
\ Therefore, condition \eqref{C.N.3} holds.

Straightforward computations provide the next $5$--atomic representing measure for our sequence 
$$
\mu = \delta_{(1,0)} + \delta_{(0,1)} + \delta_{(-1,2)} + \delta_{(-2,3)} + \delta_{(2,-1)}.
$$
\end{exemple}

We conclude this section by formulating an open problem suggested by the anonymous referee. \ We are grateful for the suggestion, and eager to work on it in the near future. 

    \begin{probleme} \ Can the results in this paper be applied to obtain a constructive treatment of the sextic moment problem with one independent cubic column relation defining a curve with smooth projective closure? \ The results in \cite{BBS} show that representable data in this setting admit either a flat extension or a quasi-flat extension that becomes flat at the next step. \ For the rank-nine sextic case, this means either a flat extension $M(4)$ of rank $9$, or an extension with $\rank M(4) = \rank M(5) = 10$. \ The results in \cite{BZ} give a constructive analysis of the flat-extension cases for cubics in Weierstrass form. \ We plan to study whether our Main Theorem can help construct the extensions and measures in the remaining general cases requiring $10$ atoms.
    \end{probleme}
  
\section*{Acknowledgments}
      The authors are deeply indebted to the referee for a detailed reading of the manuscript, for many comments and suggestions, and for several edits that have helped improve the content and presentation of the article. \ The first-named author was partially supported by  U.S. NSF grant DMS-2247167. \ The second author gratefully acknowledges financial support from the National Center for Scientific and Technical Research (CNRST), Morocco, through the ``PhD-ASsociate Scholarship -- PASS'' Programme.

\bigskip
{\bf Authors' Addresses}:
\begin{itemize}
    \item \ Ra\'ul E. Curto, Department of Mathematics, The University of Iowa, Iowa City, Iowa 52246, U.S.A.; raul-curto@uiowa.edu
 
\item \ Fatiha El Kouraimi, Laboratory of Mathematical Analysis and Applications, Faculty of Sciences, Mohammed V University in Rabat, Rabat, Morocco; fatiha.elkouraimi@um5r.ac.ma

\item \ Kaissar Idrissi, Laboratory of Mathematical Analysis and Applications, Faculty of Sciences, Mohammed V University in Rabat, Rabat, Morocco; i.kaissar@um5r.ac.ma

\item \ El Hassan Zerouali, Laboratory of Mathematical Analysis and Applications, Faculty of Sciences, Mohammed V University in Rabat, Rabat, Morocco; elhassan.zerouali@fsr.um5.ac.ma
\end{itemize}
\end{document}